# Mapping the 1926 Generation: A Provenance-Aware Computational Prosopography of Barut, Eryurt, İkeda, and İnönü

**İhsan Demirel[1], Keremcan Doğan[2*]**

[1] Independent Researcher, İstanbul, Türkiye

[2] Department of Mathematics and Department of Data Science and Analytics, Gebze Technical University, Kocaeli, Türkiye

ihsan.demirel.phd@gmail.com (ORCID: 0000-0001-8742-9448)

* Corresponding author: keremcandogan@gtu.edu.tr (ORCID: 0000-0001-7071-8585)

**Abstract**

*This article examines the scientific lives of Asım Orhan Barut, Dilhan Eryurt, Masatoshi Gündüz İkeda and Erdal İnönü, all born in 1926, through provenance-aware computational prosopography. Biographies, publication catalogues, recollections and institutional records are read together; people, institutions, events and relations are linked to their documentary sources. The analysis considers national and international academic appointments, research subjects, teaching, coauthorship, doctoral genealogies and scientific legacies. The findings reveal distinct patterns of research, teaching and institutional engagement across universities in Türkiye and international scientific communities. Conflicting dates, supervision attributions and recollections are retained as historical questions rather than silently reconciled. The study respects unequal archival coverage and the individuality of these lives in the history of science in Republican Türkiye.*

## 1. Introduction

The recent history of science is documented in many forms, from scholarly publications and institutional files to correspondence, photographs and personal recollections. Each preserves a different aspect of academic life: publications record research, university records establish positions and courses, and memories recover encounters that may be absent from official archives. Read together, these materials make it possible to follow careers, institutions and scholarly relationships while attending to the limits of individual sources. Such an approach is particularly valuable for understanding the changing scientific communities of Republican Türkiye, where the preservation of records has varied considerably across disciplines and individuals.

The four scientists followed distinct paths: Barut's international theoretical physics (Inomata, Wilson, & van der Merwe, 1993), Eryurt's astrophysics in Türkiye (Küçük, 2020), İkeda's algebraic community (Koç, 2003), and İnönü's research and institution-building (Alpar, 2021). Their shared birth year defines the comparison, not an exhaustive account of scientists born in 1926 within the mathematics and physics community in Türkiye.[1] The centenary invites comparison of education, research, appointments abroad, courses, students, testimony and commemoration. The question is whether international experience sustained local communities through demonstrable research, teaching and scholarly ties, not whether these four careers formed a single school.

Prosopography compares lives through named people, institutions and dated encounters (Stone, 1971; Verboven, Carlier, & Dumolyn, 2007), without mistaking a common name or place for collaboration. Usta, Özarslantürk, and Kuluman's (2025) human-verified ITU Engineering History Collection connects disparate engineering archives through a semantic graph; the 1926 Generation Evidence Atlas (2026; hereafter ATLAS) instead follows four biographies and their comparative records. The Ulema Database offers a Turkish parallel (Atçıl, Günaydın, Kami, & Karaarslan, 2022; Atçıl & Kami, 2022), while BiographySampo illustrates linked, event-centred biography (Hyvönen et al., 2019).

The article first places these four careers in the institutional history of Republican science (Section 2), then explains the documentary corpus and research architecture (Sections 3 and 4). The biographies in Section 5 lead to the prosopographic analyses in Section 6, while Section 7 considers their broader historical significance and the possibilities opened by this pilot study.

## 2. The 1926 Cohort in the Institutional History of Republican Science

The four entered higher education after major institutional reforms. The reorganization of the Darülfünun as Istanbul University in 1933, a lasting institutional legacy of Mustafa Kemal Atatürk's Republican reforms, mattered, but research culture also required doctoral training, departments, sustained teaching and opportunities for younger scientists. Günergun and Ata (2007) trace part of this process through doctoral research after the reform. The expansion of universities in the decades following the Second World War created opportunities beyond institutional foundation dates. Demir (2003) calls for sustained historical research into Republican science; Gökdoğan (2004) demonstrates the value of critical bibliographies in Turkish mathematics. Publications, examination records, correspondence and recollections reveal disciplinary life absent from institutional chronologies.

Working in different countries could lead to lasting scientific contacts, new courses after return, or research groups established by scientists who moved to Türkiye. İnönü's later bibliographies offer another example of institutional work: by collecting publications, he traced the development of scientific disciplines, as recorded in Günergun's biographical and bibliographical compilations (n.d.-a, n.d.-b). Individual research and the preservation of disciplinary history therefore belong in the same account. International careers also arose from different circumstances. Eden and Irzık (2012) examine Richard von Mises, William Prager and Hilda Geiringer's exile in Türkiye, distinct from the circumstances of these four careers. Koç (2003) recounts İkeda's 1960 move from Japan; Küçük (2020) traces Eryurt's return from North American research to teaching at METU. Their different reasons for moving, returning and taking university positions cannot be explained by a single account of modernization.

[1] The designation ‘1926 cohort’ is not exhaustive. Adnan Şaplakoğlu (1926-2011), a fellow 1947 Ankara University graduate of Erdal İnönü, later helped establish experimental physics at METU. His trajectory intersected with Perihan Tolun and Atilla Özmen amid the 1969-70 METU conflicts and, through Özmen’s later public role after Chernobyl, with Turkey’s tea debates. These wider trajectories show how lives within the same 1926 cohort can diverge beyond the four biographies examined here.

Each scientist combined research and academic service in a distinctive way: Barut pursued theoretical physics through international appointments and visits to Türkiye; Eryurt linked stellar research with teaching and institution-building at METU; İkeda developed algebraic research and graduate education across Turkish universities; and İnönü combined mathematical physics with university leadership and the history of science (Inomata et al., 1993; Küçük, 2020; Koç, 2003; Alpar, 2021). Table 1 brings together their education, academic trajectories, research and teaching.

Table 1. Education, appointments, research, and teaching.

| Scientist | Education and academic trajectory | Research and teaching |
| --- | --- | --- |
| Barut | ETH Zürich (state scholarship, 1944); university appointments abroad; visiting teaching in Türkiye | Symmetry, scattering, particle physics and self-field QED; advanced teaching |
| Eryurt | Istanbul University (graduated 1946); research in North America; long-term appointment at METU | Solar and stellar evolution; computational astrophysics, courses and institutional development |
| İkeda | Osaka University; Hamburg fellowship (1957-1959); moved to Türkiye (1960); posts at Ege, METU and Hacettepe | Frobenius algebras, Galois theory and mathematical teaching |
| İnönü | Ankara University and Caltech; research in the United States; university appointments and teaching in Türkiye | Group theory, neutron transport and history-of-science bibliography |

*Note. Selected, overlapping stages of education, appointments, research and teaching; the table is not an exhaustive career chronology. Sources: the cited biographies and the publication and course records in ATLAS (2026).*

## 3. Research Corpus and Project Scope

The principal documentary corpus comprises 109 source carriers gathered in three intake runs: 55 in the first, 48 in the second and 6 in the third. Research seeds are researcher-curated bibliographies, source references and provisional observations used to guide discovery and matching rather than independently verify historical claims. The pre-verified seeds used here, checked before intake and reconciled with the Master, supplied 204 targeted source entries and 146 accepted research items. The supplementary entries identify sources and relevant excerpts but are not 204 further documents examined in full; the research items likewise are records rather than distinct source documents. Following reconciliation, the frozen Master contains 314 registered source identities and 8,419 source-linked Evidence entries. These entries are attributed, sometimes jointly, to Barut (1,155), Eryurt (1,579), İkeda (1,959) and İnönü (3,728). Two entries are shared between scientists, so the attribution counts are not additive (ATLAS, 2026).

The corpus includes institutional records, scholarly publications, correspondence, interviews and memorial accounts. İnönü has the largest documentary coverage; given the extent of that material, the two İnönü-related book-length sources Anılar ve Düşüncelerim by Erdal İnönü and Anılarla İnönü compiled by Halis Odabaşı were not examined in full. The source register identifies documentary materials, while the intake ledger records the scope of reading and extraction; supporting passages and locators are preserved with individual claims. Repeated recollections are not treated as independent witnesses, nor are retrospective memories assigned the same evidentiary role as contemporaneous records. Counts describe surviving documentary coverage rather than the frequency or importance of historical activity, and uncertain names, dates and relationships remain open to review.

## 4. A Provenance-Aware Research Architecture

ATLAS (2026) brings documents, passages and source-specific claims together in a canonical Master dataset, linking them to people, institutions, works, events and relationships. The source register identifies the materials consulted, the coverage ledger describes what was examined, and the evidence records preserve supporting passages and their locations; these are complementary parts of one corpus. The thematic modules organize honours and legacies (E), families (F), academic genealogy (G), and publications, writings, lectures, courses and scholarly events (P). In this architecture, an Origin is one of the four focal scientists, from whom source-linked comparisons are anchored. The K knowledge graph presents documented relationships in a form suitable for comparative analysis and public display; it does not constitute a separate historical source. Documentary statements, derived connections and unresolved identifications remain distinguishable throughout.

Table 2 distinguishes Objects (canonical entities), Occurrences (dated or bounded activities), Relations (typed connections), Claims (source-specific assertions), Specialized Records (contextual roles, family and legacy entries), and Evidence (supporting documents, passages and locators). A supervisor, coauthor, seminar participant and visitor remain different relations, even when the same names appear together. A university appointment, a remembered meeting and a coauthored article therefore remain separate kinds of evidence.

Table 2. Core ontology and evidence components.

| Type | Function | Typical content |
| --- | --- | --- |
| Object | Canonical entity | People, institutions, places, works, scientific terms |
| Occurrence | Dated or bounded record | Publications, lectures, courses, awards, conferences |
| Relation | Typed connection | Supervision, friendship, collaboration, documented contacts |
| Claim | Source-specific assertion | Attributed recollections, contested dates, quotations |
| Specialized Record | Detailed contextual entry | Affiliations, roles, family and legacy records |
| Evidence | Source support for a statement | Document, passage or locator, review information |

Figure 1 shows source archives, the corpus and researcher-curated materials entering source processing and the canonical dataset. The explicit inputs are Origins (the four focal scientists), Sources (registered archival and published documents), Seeds (researcher-curated research leads and provisional observations), and pre-verified seeds (leads checked before intake and reconciled with the Master); the outputs are source-linked Master records, E/F/P/G module datasets, the K relationship graph, comparative analyses, reconstructed CVs, and past and future genealogies, and the public website. The dataset supports both the E/F/P/G enrichment modules and the K knowledge graph, which feed the public website. The arrows represent research-data dependencies, not automatic historical verification; derived relationships remain traceable to documents.

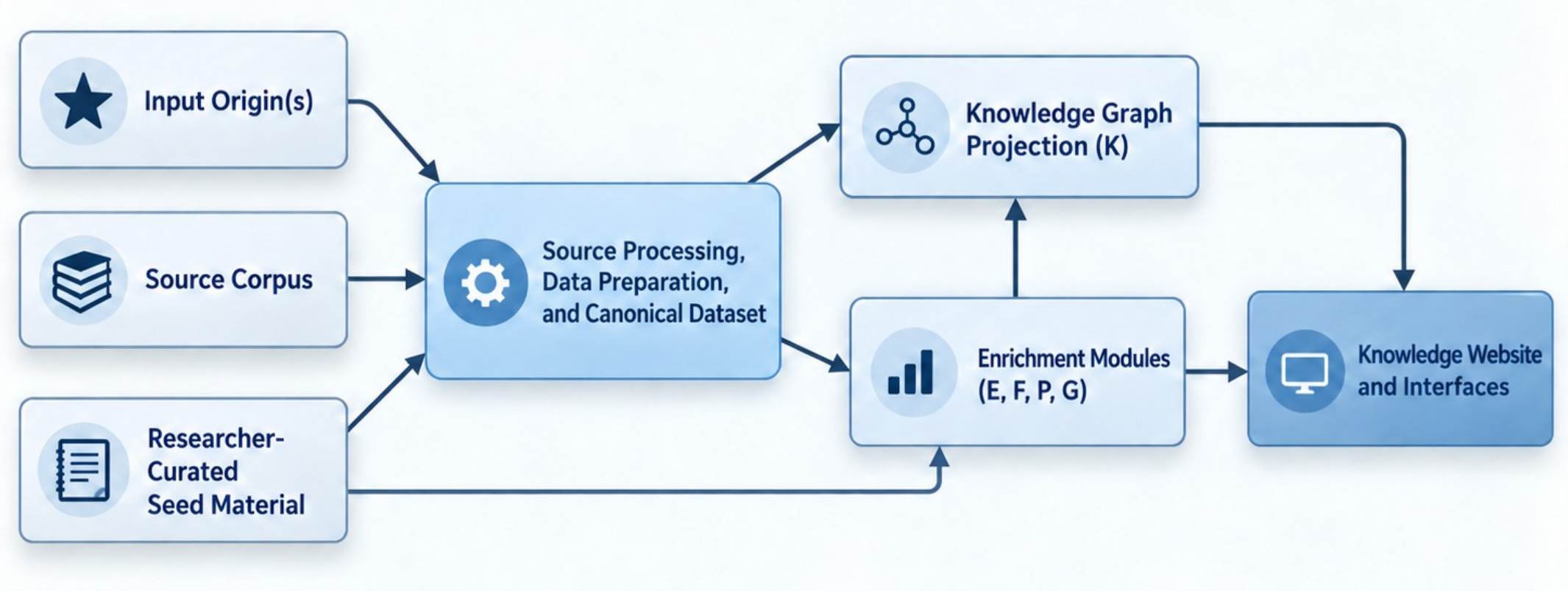

Figure 1. Evidence-to-knowledge pipeline workflow. Source: 1926 Generation Evidence Atlas (2026).

The frozen release dated 14 October 2026 supports reconstructed academic CVs, past and future academic genealogies, timelines, catalogues of publications and courses, inventories of honours, comparative tables and a selected public website. Its module outputs follow different inclusion rules: the P publication metrics do not include every catalogue item, and the K graph is a curated representation of documented relations rather than a complete list of encounters. Conflicting recollections, uncertain doctoral supervision and variant publication identities remain available for historical interpretation. In the reconstructed genealogies, formal doctoral succession is distinguished from broader mentorship; the $h_m$ and $g_m$ indices follow the method discussed by Sanyal, Dey, and Das (2020).

## 5. Four Scientific Biographies

These biographies trace education, research, academic appointments, teaching and remembrance without reducing the four lives to curriculum vitae. Selected episodes and personal recollections recovered through the evidence pipeline bring individual experiences into view alongside documented scientific work. All biographical details and selected recollections in this section come from sources assembled in the frozen ATLAS evidence pipeline; ATLAS (2026) supplies the aggregate analyses.

### *5.1 Asım Orhan Barut: An International Life in Physics*

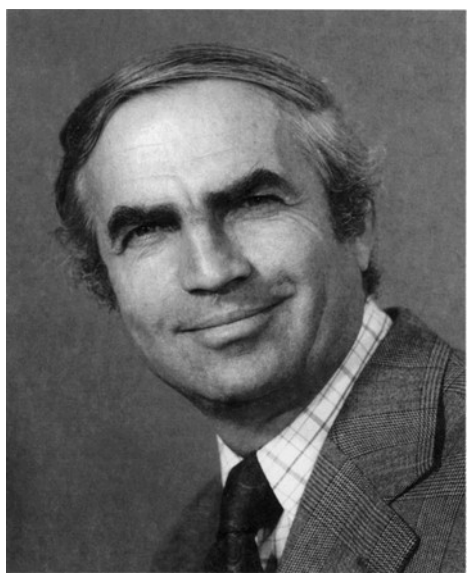

Figure 2. Asım Orhan Barut (1926-1994). Source: portrait on the unnumbered cover of the archival copy of Inomata et al. (1993).

Asım Orhan Barut was born in Malatya to Sâbit and Şerife Barut. In his own recollection, 24 June 1926 was a retrospectively assigned birth date, not a day he knew with certainty (Barut, n.d.). He remembered a visiting scholar he believed came from Erzincan as the inspiration for his first name; a separate family account mentions a visitor from Erzurum (Oralalp, 1995; Asım Orhan Barut Biography Archive, n.d.). Another remembered childhood scene has the young Barut pointing at a piece of coal and imagining a ship travelling from Türkiye to America (Oralalp, 1995). In his memoir he recalled six years on school honour lists, three in middle school and three in high school, and an illustrated commemorative book whose copy he later lost; its precise national volume and printed page remain unverified (Barut, n.d.). He later received a state scholarship and travelled from Sirkeci to Switzerland in 1944 under wartime conditions to study at ETH Zürich (Barut, n.d.). His marriage to Pierrette Gervaz in 1954 and his predominantly international professional career frame the distance between those early aspirations and his adult scientific life.

Symmetry and group-theoretic reasoning remained central to Barut's work in elementary-particle physics, scattering, atomic physics and quantum electrodynamics (Inomata et al., 1993). His contributions range from symmetry classifications to Barut-Girardello coherent states and the Barut-Zanghi model of the electron. A lighter episode places him with E. C. George Sudarshan at Milwaukee in 1966, making a five-dollar wager about quarks, an anecdote preserved in the biographical archive (Asım Orhan Barut Biography Archive, n.d.).

Barut's recorded appointments took him to Reed College, Montréal, Syracuse and Berkeley before he joined the University of Colorado at Boulder in 1962. The institutional records also preserve visiting academic activity in Türkiye, including quantum-physics teaching at Ankara University in 1969. He continued to visit Türkiye for classes and scientific meetings without taking up a permanent post there. The TÜBİTAK Science Award of 1982 recognized his research within Türkiye even while his primary professional base remained abroad (Oralalp, 1995; Duru, 1995).

Barut continued to teach during his appointments abroad and his visits to Türkiye. The documented courses include theoretical physics for senior students at Reed College, covering subjects from mechanics to general relativity; quantum physics at Ankara University's Faculty of Science in 1969; and a graduate statistical-mechanics course at the University of Colorado in 1984, later recalled by Jonathan P. Dowling (1998). As a young man he had also offered private mathematics tutoring. Yılmaz Akyıldız recalled Barut unexpectedly asking him to give lectures on differential geometry at a Trabzon gathering (Y. Akyıldız, n.d.-a). Students and colleagues remembered a drawer of individual research problems written on cards, inviting younger physicists to investigate unsolved problems (Oralalp, 1995; Duru, 1995).

Accounts of Barut's daily life extend beyond formal lectures. At the International Centre for Theoretical Physics in Trieste, the Miramare shore provided a setting for early-morning runs, evening swims and long conversations on the balcony (Dowling, 1998; Asım Orhan Barut Biography Archive, n.d.). A memorial account also recalls his Sunday walks with students to the village of Prosecco, where conversation continued outside the classroom (Asım Orhan Barut Biography Archive, n.d.). His interests in music, books and exercise recur in colleagues' recollections.

Haluk Beker remembered that Barut called his cat simply ‘Kedi’ (‘Cat’) (Oralalp, 1995). Other memories describe his swimming from Bebek to Vaniköy and back across the Bosphorus before a lecture in the 1980s, and his large personal library, which made choosing an unfamiliar book as a gift particularly difficult (Oralalp, 1995; Asım Orhan Barut Biography Archive, n.d.). Halis Odabaşı also recalled Erdal İnönü seeking assistance through family contacts when Barut's passport was taken (Odabaşı, n.d.).

Barut died in Denver, Colorado, on 5 December 1994 (Dowling, 1998). Dowling (1998) recalls his plans for a physics and mathematics centre in Türkiye. Yılmaz Akyıldız locates a memorable final encounter in the Edirne Karaağaç station building (Y. Akyıldız, n.d.-a).

### ***5.2 Dilhan Eryurt: Astrophysics Research and Teaching***

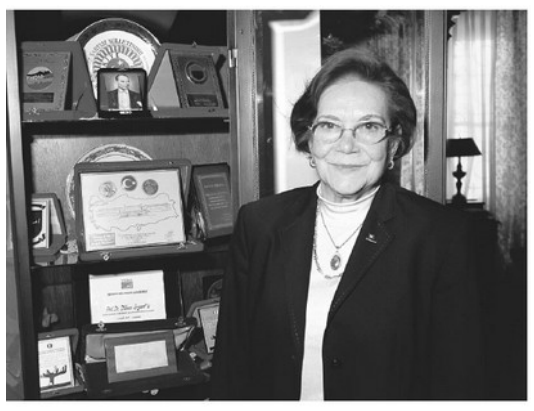

Figure 3. Dilhan Eryurt (1926-2012). Source: Küçük (2020, p. 2).

Dilhan Eryurt was born in İzmir on 29 November 1926 to Abidin and Rana Ege. She recalled singing the Onuncu Yıl Marşı (Tenth Anniversary March) with her primary-school friends in the streets, during celebrations of the young Republic (Akoğlu, 1997; Küçük, 2020). The engineer and later educator Erhan Karaesmen remembered hearing family conversations, as a child, about the outstanding mathematical ability of 'Dilhan Abla', who was described as a cosmographer (Karaesmen, 2020). At Ankara Kız Lisesi she appeared on school honour lists for three consecutive years; the Ministry's roll named her among 335 students presented with Atatürk's Nutuk (the Great Speech) and a commendation from Hasan Âli Yücel (Kalaycıoğulları, 2010; Karakaş, 2018). Her father, Abidin Ege, urged her to study and to make her education useful to her country; she regarded a copy of Atatürk's Nutuk inscribed and presented by Hasan Âli Yücel as one of her most treasured recognitions (Akoğlu, 1997). She graduated in mathematics and astronomy from Istanbul University in 1946 and completed a doctorate in astrophysics in 1953, while working within Ankara's emerging astronomy milieu. Her marriage to Turgut Mehmet Ezer in 1956 brought the surname Ezer, used in part of her scientific bibliography; after marrying Sabahattin Eryurt in 1978 she used Eryurt. Ege was her maiden surname; Ege, Ezer, Eryurt and the hyphenated Ezer-Eryurt are name variants associated with the same scholar and are cross-referenced in the publication catalogue.

Eryurt's periods in North America included research associated with Indiana University, the Goethe Link Observatory, and NASA Goddard. Akoğlu (2025) describes her work on stellar structure, the evolution of stars, and models of the early Sun. The computational demands of these questions changed markedly during her career. In her interview with Kalaycıoğulları (2010), Eryurt recalled the movement from prolonged hand calculation to computer-assisted stellar models. She later used the methods she had learned abroad in research and teaching at METU. Meliha Köse (2024) also recalls Eryurt discussing a recipe for stuffed vine leaves with the mother of the astrophysicist Alastair G. W. Cameron, one of her scientific collaborators.

At METU, Eryurt taught undergraduate and postgraduate students while continuing her stellar modelling research. She established the Astrophysics Division in 1973, and her subsequent university work included departmental responsibilities, scientific meetings, and advocacy for a national observatory (Küçük, 2020). Akoğlu (2025) follows her involvement in the preparatory work for that observatory. Her international research was recognized by the 1969 Apollo Achievement Award, while the 1977 TÜBİTAK Science Award acknowledged her scientific contributions in Türkiye.

Astronomy research at METU also faced practical difficulties. Accounts in the collected documents describe locally developed atmospheric-radiation detectors, a particle counter and a spectrometer in the astronomy group. Another account reports that a 40 cm Cassegrain telescope was obtained through AID in 1975 but had not been installed at an observing site or used by the time the account was written. A proposed second telescope was not started, and an infrared spectrometer under construction was not completed. These were projects of the astronomy group, not experiments attributed to Eryurt alone; the equipment and unfinished plans also formed part of the history of the department (METU astronomy facilities report, n.d.).

Eryurt taught quantitative astronomy to successive groups of students. The documentary course records include astronomy practicals at Ankara University, astrophysics teaching at METU beginning in 1968, an explicitly dated 1973-74 astrophysics course, and subsequent undergraduate and graduate work in stellar astrophysics; she also translated Kreiken's astronomy lectures into Turkish. At the opening of an astrophysics course in 1968 she handed her students an extensive reading list, as later recalled in the 1997 memorial material (Akoğlu, 1997). İbrahim Küçük (2020) remembers both her research environment and her instruction of students.

Colleagues also remembered details of Eryurt's working habits and hospitality. In a memoir associated with Akoğlu's 1997 profile, Halil Kırbıyık recalled her saving paper by writing on the reverse of sheets left from her father Abidin Ege's work in the 1940s. Karaesmen (2020) also recalled a letter that Abidin Ege had written in the 1940s and that was read at a later meeting on girls' education. Family friends remembered afternoon gatherings at her Mebusevleri home, where she personally served coffee in special cups acquired during travels abroad (Köse, 2024).

Eryurt died in Ankara on 13 September 2012 (Köse, 2024). Her role in stellar modelling, the teaching of astrophysics, and the long effort to establish observational infrastructure continued through students and colleagues (Küçük, 2020). The preservation of her personal archive was less secure. Akoğlu (2025) and Karakaş (2018) report that some records, including the inscribed Nutuk, were recovered from material set aside for recycling at the Court of Cassation. Their recovery underscores the importance of preserving her archive.

### ***5.3 Masatoshi Gündüz İkeda: Migration, Algebra, and Mathematical Culture***

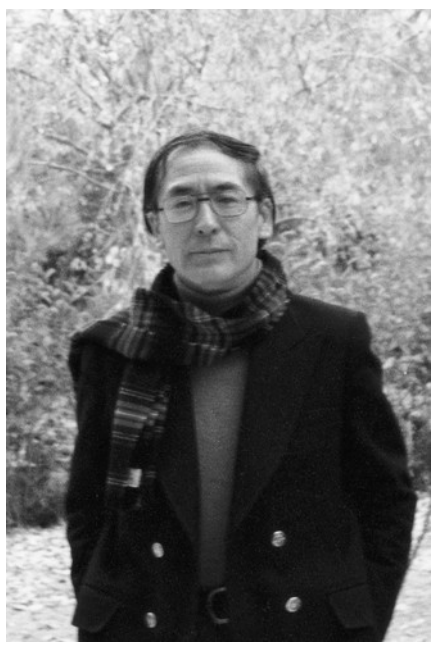

Figure 4. Masatoshi Gündüz İkeda (1926-2003). Source: Koç (2003, frontispiece).

Masatoshi Gündüz İkeda was born in Tokyo on 25 February 1926 to Junzo and Yaeko Ikeda and trained in mathematics at Osaka University. In a 1996 interview he recalled immersing himself in books as a child, even organizing a small secret code-sharing group of friends inspired by his reading; he saved pocket money to buy mathematics books and science periodicals from the bookshops of Kanda (Tok, 1996). The life and mathematics of Évariste Galois strengthened his interest in algebra, before advanced work within the circles of Kenjiro Shoda and Tadasi Nakayama (Koç, 2003). During his Alexander von Humboldt fellowship in Hamburg (1957-1959), İkeda met Emel Ardor through the Foundation's social activities. Ardor was also a Foundation fellow, and their conversations about Türkiye and Turkish deepened his interest in the country (Koç, 2003, p. 463). He migrated to Türkiye in 1960, married Emel Ardor in 1964, became a citizen that year and adopted the name Gündüz (Matematik Dünyası, 2003). Family records also name his sons Sinan and Kâzım İlhan.

İkeda's research centred on algebra, from Frobenius and quasi-Frobenius algebras to algebraic number theory and problems involving absolute Galois groups. Koç (2003) describes how these subjects developed across his early and later publications, including his contribution to work connected with a conjecture of Neukirch. The same research tradition underlies several terms bearing İkeda's name, treated in the scientific-legacy section below. In Türkiye he continued his algebraic research while teaching and supervising younger mathematicians. İkeda also collaborated on a mathematical paper with his son. In 1999, he and his son Kâzım İlhan İkeda jointly published 'Two Lemmas on Formal Power Series' in the Turkish Journal of Mathematics (Prof. Dr. Masatoshi Gündüz Ikeda, n.d.).

İkeda held appointments at Ege University, METU and Hacettepe University; the records also document connections with Ankara University, posts abroad and later ties to the Feza Gürsey Institute (Akyıldız, 2003; Koç, 2003). A recollection preserves an important choice before the Turkish move: Helmut Hasse wanted him to remain in Hamburg, but also directed him towards Cahit Arf, helping create the path by which İkeda became part of the Turkish mathematical community (Matematik Dünyası, 2003). His later honours included the 1979 TÜBİTAK Science Award (Matematik Dünyası, 2003). These were appointments and professional ties at different times, not one uninterrupted affiliation.

The surviving course record gives substance to İkeda's teaching: statistics for Ege University's medical faculty; Galois algebras, Galois extensions and embedding problems; Algebra I and II; higher algebra and algebraic geometry; graduate summer-school instruction; complex analysis; advanced calculus; and number theory. Koç (2003, pp. 461-462) also describes the breadth and rigour of his classroom teaching. Seminars and doctoral supervision extended this work beyond classrooms. Students and colleagues also remembered occasions outside the university: students remembered an evening at the Akbulut family home in İzmir, while Langlands later described visits involving Cahit Arf, shared dinners, an island excursion and a castle walk. Langlands later recalled a mathematical insight in his İzmir hotel room (Matematik Dünyası, 2003; Langlands, n.d.-a, n.d.-b).

Colleagues and students also recalled İkeda beyond mathematics. They describe his interest in historical subjects and in discussing places from the past. They also recalled his astonishment when an unexpected mathematical step worked out (Tok, 1996; Akyıldız, 2003).

Ersan Akyıldız (2003) recalled İkeda reading widely about the Hittites and carrying detailed conversations about İznik, Hannibal and Anatolian history. Akyıldız also reported a joke about the unproved Artin conjecture: İkeda said that, if he never solved it, his gravestone might read, ‘He tried and tried, but could not solve it’ (in the Turkish recollection, ‘Uğraştı uğraştı ama çözemedi’). He was joking; no such inscription has been documented (Akyıldız, 2003, p. 4).

İkeda died on 9 February 2003 (Akyıldız, 2003; ODTÜ Mathematics Department, 2003). Departmental memorial correspondence records colleagues' responses and calls to preserve his writings and teaching traditions. A room bearing his name and later studies of his doctoral students are further forms of remembrance (Eden, 2026).

### *5.4 Erdal İnönü: Physics, Institutions, and Science Policy*

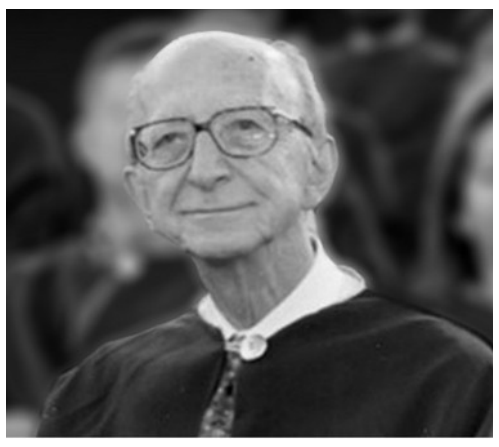

Figure 5. Erdal İnönü (1926-2007). Photograph: Sabancı University Archive, reproduced in Alpar (2021).

Erdal İnönü was born in Ankara on 6 June 1926, the son of İsmet İnönü, the second president of the Republic, and Mevhibe İnönü. Accounts of his youth recall a conversation with his father over whether to choose physics or philosophy; İsmet İnönü encouraged him towards physics (Hacınlıyan, 2009; Saçlıoğlu, n.d., 2013). Another family story relates that the opening date of the Faculty of Science was brought forward out of consideration for Mevhibe İnönü's concerns; the memoir sources are presented as recollections of the family's circumstances, not an independently established causal history of the faculty (Saçlıoğlu, n.d., 2013). A reproduced entry in the 1942-1943 İftihar Kitabı (illustrated school book of honour) identifies him as a pupil at Ankara Gazi Lisesi (school number 1123); Can Yücel and Gazi Yaşargil also appear in accounts of that volume, although the precise original page remains unverified (ATLAS, 2026). After physics studies at Ankara University, İnönü continued at Caltech. His 1978 UNESCO curriculum vitae dates the doctorate to 1951, whereas the Caltech thesis record gives 1952; this documentary difference is retained explicitly instead of being silently harmonized (İnönü, 1952, 1978).

İnönü's research with Eugene Wigner produced the 1953 paper associated with the İnönü-Wigner contraction, a lasting concept in mathematical physics. Dereli (2007) explains the significance of the contraction and situates it within İnönü's broader physical research. This result belonged to his wider theoretical-physics research and later teaching of mathematical methods. Günergun's biography situates this scientific work in the development of İnönü's later university career (Günergun, n.d.-a).

After returning to Türkiye, İnönü taught at METU and elsewhere, contributed to the founding of TÜBİTAK, supported the establishment of TÜBA and became founding director of the TÜBİTAK Basic Sciences Research Institute. He also chaired the Turkish Physical Society and was among the founders of the Turkish Physics Foundation (Hacınlıyan, 2009; Yalçın, 2007; Alpar, 2021). In public office he served as Deputy Prime Minister and Minister of State (1991-1993) and Foreign Minister (1995) (Hacınlıyan, 2009; Günergun, n.d.-a). He also helped colleagues with practical difficulties. Meral Serdaroğlu recalled that, while preparing the 1982 international group-theory meeting at Boğaziçi University, İnönü wrote to the foreign minister and contacted diplomats over visa restrictions affecting invited Israeli physicists (Serdaroğlu, n.d.). His connections with Cahit Arf also feature in later biographical writing and dramatic portrayal (Sertöz, 2001, 2013).

İnönü's scholarly work moved between mathematical physics, teaching and the writing of scientific history. Dereli (2007) explains the contraction developed with Wigner; Günergun (n.d.-b) and Bahadır (2018b) discuss his bibliographies and histories of Turkish science. Source-attested courses include theoretical mechanics at Ankara University, theoretical physics, quantum mechanics, mathematics and mathematical methods for physicists, statistical mechanics, transport theory and the history of science at METU and later Sabancı University. Cengiz Yalçın (2007) recalled that İnönü typed weekly problem sheets with carbon copies, and that students competed to earn a copy by solving the problems at the board.

Colleagues recalled İnönü's personal encouragement and help. Metin Gürses (2026) recalls his inviting a younger physicist to stop on a METU staircase and notice the view and the encouraging exclamation ‘Yaşa!’ that greeted good news; the latter expression is also recalled independently in the Odabaşı reminiscences (Odabaşı, n.d.). Yılmaz Akyıldız describes receiving travel money from İnönü's own pocket when institutional procedures would have taken too long (Y. Akyıldız, n.d.-b).

Some personal recollections preserve İnönü's humour at home. When his wife Sevinç noticed a mouse, he asked, ‘Sevinç, am I a cat?’ (TÜSES, 2010, p. 2). Mahmut Hortaçsu also remembered a secretary typing his writings on the small typewriter inherited from his father (Hortaçsu, n.d.).

İnönü died in Houston on 31 October 2007 (Günergun, n.d.-a). Alongside the İnönü-Wigner contraction, his bibliographic studies and science-history courses created resources for later scholars. Memorial accounts also recall his reaction to Barut's death: he was reportedly among the first to contact Barut's family and took an interest in funeral arrangements (Asım Orhan Barut Biography Archive, n.d.). The family account recalls their personal friendship.

## 6. Prosopographic Perspectives

### *6.1 Shared People and Institutions*

The analysis in this section draws solely on sources and records assembled in the frozen ATLAS evidence pipeline. The four careers crossed through universities, awards, colleagues and scientific meetings, though often at different dates and in different roles. The comparison below counts a shared person or institution only when the graph records a distinct, evidence-linked relationship with each of the named scientists. Mentioning a name in several documents is insufficient. The frozen K Run3-v75 projects 834 nodes and 1,817 typed edges. Excluding the four Origin nodes, 778 people or institutions connect to exactly one of the four scientists; 44 connect to exactly two, five to exactly three and three to all four. These 830 third-party nodes differ from Table 3 documentary counts and need not imply collaboration. Table 3 compares source-attributed people and institutions (Objects in Table 2), alongside Occurrences, Relations and Claims. Counts indicate documentary coverage, not scientific influence; their differences partly reflect the unequal survival and scope of archival materials.

Table 3. Documented people, institutions, activities, relationships, and claims by scientist.

| Scientist | People | Institutions | Occurrences | Relations | Claims |
| --- | --- | --- | --- | --- | --- |
| Barut | 117 | 64 | 164 | 164 | 399 |

| Scientist | People | Institutions | Occurrences | Relations | Claims |
| --- | --- | --- | --- | --- | --- |
| Eryurt | 105 | 60 | 155 | 192 | 249 |
| İkeda | 303 | 56 | 202 | 269 | 201 |
| İnönü | 449 | 146 | 523 | 745 | 661 |

*Note. Master Run12-v75 counts include each scientist among the people recorded; entities may occur in more than one biography. These are documentary-coverage figures, not measures of influence or K graph totals. İnönü’s larger counts reflect the more extensive surviving record. Source: ATLAS (2026).*

Ankara University supplies one institutional point of reference across the four careers: İnönü studied physics there, Eryurt worked in its astronomical environment, İkeda had documented mathematical and professional contacts, and Barut visited to teach quantum physics in 1969 (İnönü, 1978; Kalaycıoğulları, 2010; Koç, 2003; Duru, 1995). These roles belonged to different periods. Their connections to the university do not establish that they worked together or even held appointments at the same time. Their TÜBİTAK Science Awards offer another point of comparison. The four received separate TÜBİTAK Science Awards: İnönü in 1974, Eryurt in 1977, İkeda in 1979 and Barut in 1982. Awards document recognition, while university records document teaching and appointments; neither kind of evidence should automatically be translated into coauthorship or personal influence.

Feza Gürsey offers a particularly revealing set of four-origin connections. Dereli (2007) describes his longstanding scientific association with İnönü, while Karaesmen (2020) recalls Gürsey and İnönü helping Eryurt develop scientific contacts at METU. Ersan Akyıldız (2003) identifies Gürsey, together with Cahit Arf, on İkeda's 1969 professorship committee. Gürses (2026) also recalls meetings involving Barut, İnönü and Gürsey, and Duru (1995) situates Barut in the same wider theoretical-physics circle.

Table 4. Shared persons and institutions with documented connections to three or four careers.

| Shared careers | Common person or institution | Historical significance |
| --- | --- | --- |
| Four-person | Feza Gürsey | Recorded connections to all four scientists |
| Four-person | Ankara University | Separate periods of study, teaching, appointments and scientific contacts |
| Four-person | TÜBİTAK | Four Science Awards in 1974, 1977, 1979 and 1982 |
| Eryurt, İkeda, İnönü | METU | Distinct astrophysics, algebra, physics and institutional contributions |
| Eryurt, İkeda, İnönü | TÜBA | Separate membership, recognition and other academic roles |
| Eryurt, İkeda, İnönü | Yavuz Nutku | Different recorded educational and professional contacts |
| Barut, İkeda, İnönü | Yılmaz Akyıldız | Distinct encounters, teaching connections and recollections |
| Barut, Eryurt, İnönü | Osman Bahadır | Separate history-of-science writing and editorial activities |

*Note. Entries record separately sourced relationships with three or four careers and do not, by themselves, establish collaborative research. Source: ATLAS (2026).*

The strongest three-person institutional setting is METU, where Eryurt's astrophysics teaching, İkeda's algebraic seminars and İnönü's physics and institutional responsibilities belonged to different yet overlapping traditions (Küçük, 2020; Koç, 2003; Alpar, 2021). TÜBA is another shared institutional node for Eryurt, İkeda and İnönü, through separately recorded membership and recognition. The third Eryurt-İkeda-İnönü intersection is the physicist Yavuz Nutku. A talk recollection attributed to Tekin Dereli places Eryurt and Nutku among those joining METU's teaching staff in September 1973; other documents associate Nutku separately with İkeda and İnönü in teaching and professional settings (Dereli, n.d.; ATLAS, 2026).

Among the other three-person connections, Yılmaz Akyıldız links Barut, İkeda and İnönü through teaching and reminiscences. His accounts concern Barut and İnönü, while an account by Ersan Akyıldız describes İkeda's professorship and a memorial source places Yılmaz Akyıldız in the mathematical summer-school setting associated with İkeda (Y. Akyıldız, n.d.-a, n.d.-b; E. Akyıldız, 2003; Matematik Dünyası, 2003). Osman Bahadır connects Barut, Eryurt and İnönü through separate historical writings and editorial work (Bahadır, 2018a, 2018b, 2019). The Feza Gürsey Institute constitutes another institutional connection: İkeda is documented through his research affiliation there from the late 1990s into the early 2000s, while İnönü's separate scientific affiliation and institute-related publications appear in the institutional record from the mid-1990s onward (Akyıldız, 2003; Koç, 2003; Alpar, 2021; ATLAS, 2026).

The annual illustrated İftihar Kitabı volumes issued by the Maarif Vekâleti (Ministry of Education) offer a parallel in the early lives of Barut, Eryurt and İnönü. Barut recalled six consecutive years on school honour lists, three in middle school and three in high school, and an illustrated book since lost; a separate Malatya school record survives (Barut, n.d.; Malatya Gazeteciler Cemiyeti, 2022). Eryurt appears in an Ankara Girls' High School honour-book photograph; accounts report repeated distinctions and Hasan Âli Yücel's gift of an inscribed Nutuk (Akoğlu, 2025; Karakaş, 2018). A reproduced page of the 1942-1943 İftihar Kitabı pictures İnönü as an Ankara Gazi Lisesi pupil, with recollections of further appearances (Uludağ, 2020). The knowledge graph already links Eryurt and İnönü through a shared honour, but Barut's lost book cannot be matched to theirs. These records illuminate school recognition in Republican Türkiye without establishing a single shared volume or another three-person K intersection (ATLAS, 2026). A later illustrated account offers a different kind of early-life evidence for İkeda. In Sinancan Kara's 2023 comic, a ‘1957 science scholarship’ and an encounter with Emel Ardor at a scholarship recipients' gathering are depicted, but the scholarship is not named; it cannot be identified as a MEXT/Monbukagakushō award or equated with İkeda's separately documented Humboldt fellowship on this basis alone (Kara, 2023; Koç, 2003).

Exactly two-person intersections number 44; they are distinct from the 778 third-party nodes exclusive to a single scientist. They are distributed across the six pairs as Barut-Eryurt 0, Barut-İkeda 0, Barut-İnönü 18, Eryurt-İkeda 1, Eryurt-İnönü 17 and İkeda-İnönü 8. A person or institution shared by three or four careers is excluded from these pair totals. The appearance of a name in multiple source records does not by itself create a graph link.

The names in these pair counts represent quite different historical relationships. Halis Odabaşı's connection with Barut involves the co-editing of E. U. Condon's collected writings; his separate recollections concern İnönü. Editing the collection does not make either man a coauthor of Condon's original work (Odabaşı, n.d.). Ahmet T. Alan also appears in the Barut-İnönü group through distinct bibliographic and meeting records, including a 2005 workshop programme (Özel, 2008). Eryurt and İkeda have one exclusive shared institutional node, the TÜBİTAK Basic Sciences Research Group; their METU and TÜBA associations occur at the three-person level.

The Eryurt-İnönü group includes Cemal Aydın, recorded with both at the 1997 opening of the TÜBİTAK National Observatory, as well as M. Ali Alpar, whose astrophysics and institutional connections place him in the documented histories of Eryurt and İnönü (Alpar, 2021; ATLAS, 2026). Among the İkeda-İnönü connections is Sait Akpınar: he appears with İkeda in a mathematics-group photograph (Tozar, 1994), while İnönü discussed Akpınar's 1940 Göttingen doctoral research in his 1973 account of Turkish physics and later wrote ‘Erdal İnönü'nün Gözüyle Sait Akpınar’ (İnönü, 1973, 1997). Cahit Arf also connects their professional histories in distinct, documented ways. İkeda met Arf after moving to Türkiye; they later helped sustain METU's algebra seminars and collaborated in mathematical meetings (Matematik Dünyası, 2003; Koç, 2003). İnönü worked alongside Arf at METU and served with him on TÜBİTAK's Science Board, on which Arf was the first chair and İnönü a vice-chair (Tozar, 1994; Sertöz, 2013).

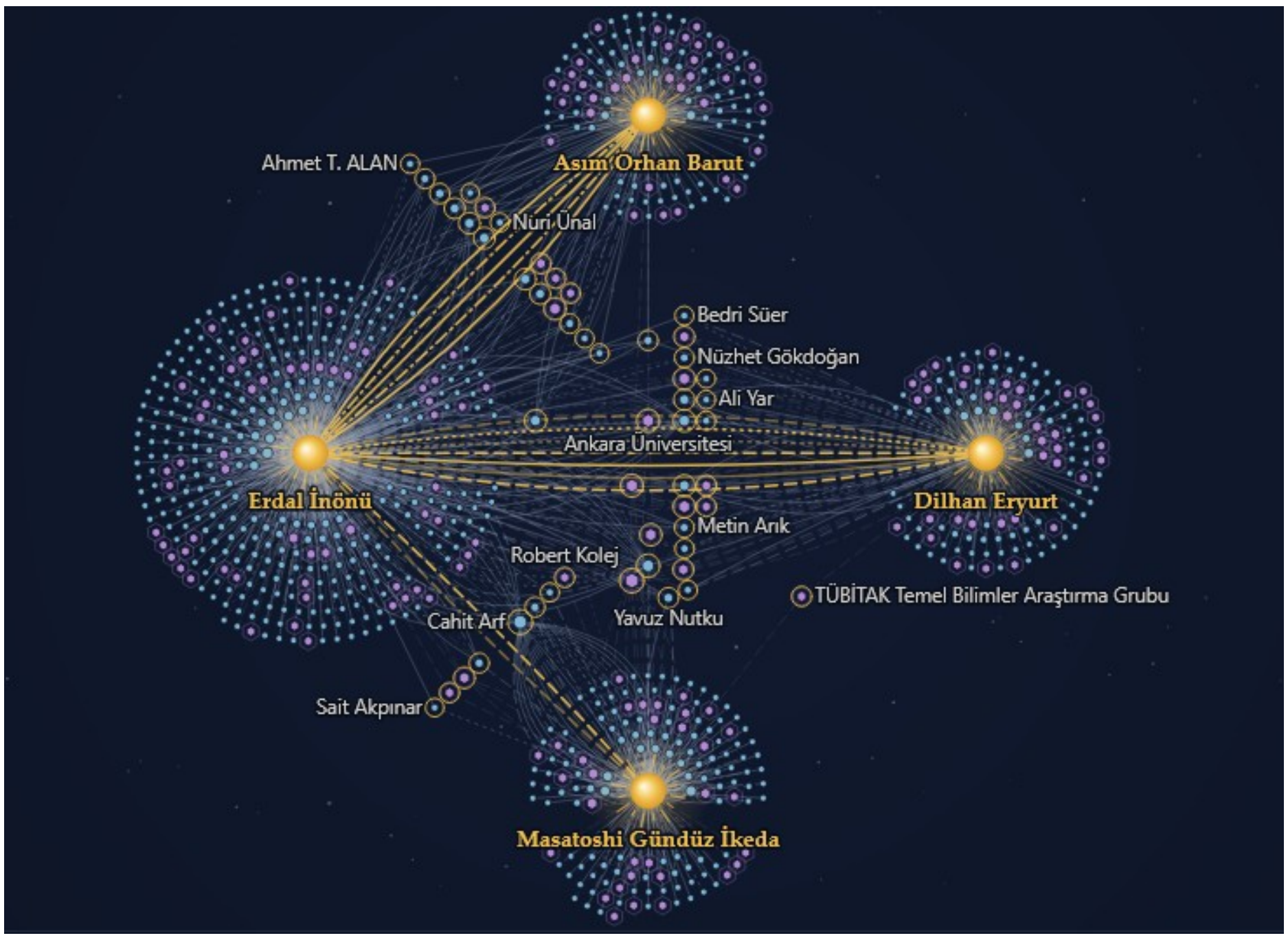

Figure 6. Historical K-R8 network visualization. Source: ATLAS (2026), public website.

In the documented direct connections among the four Origin scientists, İnönü is linked to each of the other three. Frozen K Run3-v75 contains 14 Origin-Origin graph edges (five Barut-İnönü, seven Eryurt-İnönü and two İkeda-İnönü), carrying 16 underlying Master Relation records. Multiple source relations can project to the same graph edge, so 14 edges must not be presented as 14 independently established events, coauthored publications or extra members of the 52 third-party intersections. Separately, the Master Objects inventory records 162 objects exclusive to Barut, 137 to Eryurt, 352 to İkeda and 536 to İnönü. These counts reflect evidence coverage rather than scientific distinction; absent links cannot establish the absence of contact.

Origin-to-Origin links vary by type. Barut and İnönü were friends and attended scientific meetings; according to Halis Odabaşı's account, İnönü helped Barut leave Türkiye after a passport restriction over military-service status during a conference visit in the early 1960s, bringing the matter to his father, then Prime Minister İsmet İnönü (Odabaşı, n.d.; Y. Akyıldız, n.d.-a). Eryurt joined METU on İnönü's invitation in 1968; both attended the 1997 opening of the TÜBİTAK National Observatory (Akoğlu, 1997; Alpar, 2021). İkeda and İnönü received TÜBİTAK Science Awards and were separately recorded as TÜBA members, institutional links rather than evidence of joint research (Matematik Dünyası, 2003; ATLAS, 2026).

In the identified authorship subset, none of the six pairs among the four scientists shares an identified coauthor. The separate coauthorship network, built from resolved author identities and their identified publications, contains 211 people, 310 links and four disconnected components. This separation does not rule out exchanges at meetings or through other means. Alongside the Eryurt-İkeda-İnönü METU constellation and the distinct Gürsey ties, these results show that shared institutions did not necessarily lead to shared publications.

### *6.2 Research Subjects and Scientific Collaboration*

The publication catalogue traces how the four scientists' research subjects shifted over time. Documented titles can be grouped into successive five-year periods, although a later concentration on a subject does not mean that earlier interests were abandoned. Authorship and publication measures retain their stated identity and inclusion rules, so catalogue descriptions and unresolved work identifications are not automatically counted as distinct research publications.

Barut’s recorded work moves from S-matrix and scattering problems in the 1950s and early 1960s towards group representations and dynamical symmetries, with subsequent concentrations in particle models and self-field approaches to quantum electrodynamics. These subjects overlap across decades rather than succeeding one another cleanly. His collaborative publication record also shows continuing partnerships: The publication catalogue records 14 joint works with M. Božić (1987-1994), 14 with İsmail Hakkı Duru (1973-1994), and 12 with Ryszard Rączka (1965-1994). These dates identify sustained partnerships but do not measure the importance of each contribution. For Eryurt, the published research moves from stellar pulsation and solar models to questions about stellar evolution and first-generation stars. 16 recorded works with Alastair G. W. Cameron (1962-1972) belong to her North American research connections, while 6 with Nilgün Kızıloğlu (1980-1994) reflect a different, later period of collaborative work. Küçük (2020) places the latter decades in the context of her teaching and institutional work at METU.

İkeda’s publication history has recurring concentrations in Frobenius algebras and Galois theory. The title classifications move between these subjects more than once, and a small group of later titles concerns coding theory and bent functions. His 5 recorded joint works with Tadasi Nakayama date from 1950-1955, before his migration to Türkiye. By contrast, later joint works with Ersan Akyıldız and İsmail Ş. Güloğlu are dated to 1996-1999. Koç (2003) describes the wider algebraic community in which İkeda taught. İnönü’s early publications concern group representations and, subsequently, neutron transport and reactor physics; historical bibliography and writing about science become more visible in later periods. 4 recorded joint works with Eugene Wigner belong to 1952-1957. His later historical output should not be read as an uncomplicated replacement for physics, because the classified record includes publications, essays, and posthumous items of different kinds. Collaborations could begin during training, around a specific problem or across later appointments; coauthorship counts therefore complement rather than replace evidence from teaching, supervision and personal testimony.

### *6.3 Academic Genealogy, Publications, and Teaching*

Doctoral supervision, joint research and classroom teaching document different academic relationships. Genealogical counts require attention to the distinction between a sole adviser, joint supervision and contextual mentorship. Academic genealogy follows individual routes through teachers and doctoral students, drawing on the Mathematics Genealogy Project (n.d.) and additional biographical evidence. Eden (2026) provides a separate account of İkeda's descendants. The surviving backward paths end at Ernst Baumann for Barut, Kenjiro Shoda for İkeda and Robert Frederick Christy for İnönü. Eryurt's doctoral line is less certain: records differ over the roles of Tevfik Okyay Kabakçıoğlu and Egbert Adriaan Kreiken. The diagram follows the Kabakçıoğlu line, while acknowledging Kreiken's scientific mentorship; neither choice settles the conflicting testimony. Historical uses of 'advisor' also differ from today's formal PhD supervision.

The registered Mathematics Genealogy Project and AstroGen records identify Tevfik Okyay Kabakçıoğlu as Eryurt's doctoral adviser for her 1953 Ankara degree (ATLAS, 2026). By contrast, Bahadır (2018a) associates the completion of her doctoral work with Egbert Adriaan Kreiken. Köse (2024) and Eryurt's own retrospective interview (Kalaycıoğulları, 2010) describe their subsequent scientific and institutional work together; Eryurt dates Kreiken's appointment to Ankara's Astronomy Institute to 1954. These accounts must be distinguished as formal doctoral attribution, retrospective testimony and later mentorship. The chronology calls for examination of the original university records, not a presumed resolution of the discrepancy.

The nearest recorded common academic predecessors are Ferdinand von Lindemann for Eryurt and İkeda; Carl Friedrich Gauss and Bernhard Friedrich Thibaut, equally close by the number of recorded links, for Eryurt and İnönü; and Ernst Eduard Kummer for İkeda and İnönü. Thibaut is the nearest common predecessor of Eryurt, İkeda and İnönü, followed on recorded alternative lines by Gauss and Abraham Gotthelf Kästner. Barut's documented route ends at Baumann, so no common predecessor with him or with all four is established. 'Nearest' means the fewest combined recorded links, not proximity of intellectual influence. The uncertainty over Eryurt's doctoral adviser is separate from Kreiken's own academic ancestry. Kreiken's documented academic predecessors are retained as a contextual mentorship branch, separate from the primary formal doctoral-adviser lineage used for the common-predecessor calculations.

The frozen G Run12-v75 primary doctoral profile (V0) records five direct doctoral descendants and 46 later descendants for Barut (51 total); five direct and nine later descendants for Eryurt (14 total); sixteen direct and 206 later descendants for İkeda (222 total); and one direct and fourteen later descendants for İnönü (15 total). This is a count of unique persons reachable under the stated formal doctoral-adviser inclusion rule, not a ranking of teachers or a tally of everyone who attended their courses. The Barut attribution excludes one candidate whose formal supervision remains unresolved. For İkeda, the reconciled sixteen-link primary reading differs from stricter record-confirmed (ten direct, 201 total) and first-adviser (fourteen direct, 77 total) sensitivity profiles. A contextual mentorship connection, including the disputed Cemal Koç account for which a thesis registry names Muzaffer Kula, must not be silently promoted into a certified doctorate; Eden’s (2026) separate list of seventeen and unknown institutional affiliations further demonstrate the importance of stated inclusion rules.

Table 5. Documented supervision and academic-lineage indicators.

| Lineage measure | Barut | Eryurt | İkeda | İnönü |
| --- | --- | --- | --- | --- |
| PhD students | 5 | 5 | 16 | 1 |
| Master's students recorded | 0 | 3 | 0 | 2 |
| Doctoral descendants (primary) | 5 + 46 = 51 | 5 + 9 = 14 | 16 + 206 = 222 | 1 + 14 = 15 |
| Maximum generation depth | G5 | G3 | G5 | G5 |
| Mentorship indices ($h_m$, $g_m$) | 2, 4 | 1, 1 | 5, 7 | 1, 1 |
| G2/G1 ratio | 4.60 | 0.60 | 3.19 | 2.00 |

*Note. G1 indicates direct formal doctoral descendants and G2 their documented doctoral students; all totals are unique-person counts on the frozen G Run12-v75 primary V0 profile. G2/G1 is a ratio of the first two generations, not a growth rate for an institution. Alternative record-confirmed, first-adviser and broader mentorship profiles are reported separately in the G module and are not interchangeable with these primary figures. Source: ATLAS (2026).*

The mentorship h-index asks how many direct doctoral descendants have supervised at least that many doctoral students themselves; the g-index is based on the aggregated supervision counts of the leading direct descendants. In frozen G Run12-v75 the primary-profile ($h_m$, $g_m$) pairs are Barut (2, 4), Eryurt (1, 1), İkeda (5, 7) and İnönü (1, 1). The respective G2/G1 ratios are 4.60, 0.60, 3.19 and 2.00. All values depend on the documentary coverage and supervision inclusion rule; alternate profiles yield different results.

Four of Barut’s five direct doctoral students have recorded University of Colorado degree affiliations, while the institution of the fifth is not securely identified; a further supervision candidate is kept unresolved rather than counted as a sixth. Eryurt’s five primary doctoral students and İnönü’s one are associated with Türkiye. Some of İkeda’s doctoral institutional affiliations remain unknown, precluding a complete national distribution. An unknown institution does not make a documented student disappear. Some supervision relationships were also research partnerships: Barut and his doctoral student İsmail Hakkı Duru share 14 catalogue works, while Eryurt and Nilgün Kızıloğlu share 6. These works and the genealogical records capture distinct, partly overlapping kinds of academic relationship.

Table 6. Documented publications, writings, teaching, and academic activities.

| Indicator | Barut | Eryurt | İkeda | İnönü |
| --- | --- | --- | --- | --- |
| Publications; other writings | 607; 39 | 47; 2 | 56; 6 | 124; 34 |
| Publications admitted to dated metrics | 589 | 46 | 48 | 104 |
| Recorded posthumous items | 9 | 0 | 1 | 7 |
| Talks (documented role) | 27 (11) | 6 (4) | 10 (10) | 67 (67) |
| Courses (documented role) | 7 (6) | 8 (8) | 20 (19) | 18 (18) |
| Organized events (documented role) | 32 (20) | 3 (3) | 7 (7) | 17 (17) |

*Note. Publications and writings are frozen P Run2 catalogue totals; the dated metric series uses a narrower inclusion rule, including exclusion of an otherwise dated İkeda catalogue record. Parentheses indicate activities with a documented personal role, not all instances of attendance or affiliation. Reprints and collected works do not necessarily constitute new research; posthumous dating and uncertain identities remain qualified. Source: ATLAS (2026).*

Table 6 places courses, writings and other activities alongside publication chronology. In the frozen P Run2 metric series, Barut’s dated record spans 1951-1998, with publications in 43 of 48 years (89.6%), 12.27 included works per year and a longest empty-year gap of two years; Eryurt’s 1956-1994 series covers 24 of 39 years (61.5%), 1.18 works per year and a five-year gap; İkeda’s 1950-2009 series covers 28 of 60 years (46.7%), 0.80 works per year and a nine-year gap; İnönü’s 1945-2026 series covers 47 of 82 years (57.3%), 1.27 works per year and a thirteen-year gap. Rates divide publications admitted to the dated metric series by the inclusive first-to-last interval. İkeda has 49 catalogue works with a year, but one does not enter the 48-work metric series; the catalogue and metric denominators should not be conflated. Terminal years for Barut (1998), İkeda (2009) and İnönü (2026) include posthumous material, not continuing lifetime research.

### *6.4 Scientific Legacy and Remembrance*

Scientific legacy is visible in named results, later methods, students, courses, commemorations and the survival of rooms, archives, notebooks, letters, photographs and biographies, but these materials do not provide interchangeable measures of influence.

Barut's named contributions include Barut-Girardello coherent states and their analytic representation, the Barut-Zanghi electron model, his self-field approach to quantum electrodynamics, the Barut lepton-mass formula, the Barut second-order equation and the Euler-Lagrange-Barut (ELB) equation. Photon-added and quasi-Barut-Girardello constructions remain variants rather than automatically new eponyms. His teaching, books, problem discussions, and the Barut Memorial Lecture series form other strands of remembrance (Dowling, 1998). The original Barut Memorial Lecture posters (1998-2004) include an explicit Barut Foundation support credit for a Boğaziçi University event, without establishing that the Foundation organized every lecture (Barut Memorial Lecture, 1998-2004). Memorial objects include a bronze bust at the Karaağaç centre, a bust also reported at Trakya University's Physics Department, and an artwork called ‘Barut Ebrusu’ (‘Barut marbling’); the two bust reports have not been established as separate objects. Honours recorded for him include American Physical Society fellowship (1966), an Alexander von Humboldt Senior Scientist designation (1974-1976), the TÜBİTAK Science Award and a Karadeniz Technical University honorary doctorate (1982), an İnönü University honorary doctorate (1987), and a reported Bilgi Çağı Award (1991). Recollections also describe his book collection as accessible to students, although its present custodian is unknown.

Eryurt's scientific names include 'Ezer's evolutionary code' and the Ezer-Cameron model family; the related ANKİ stellar-evolution software is not itself an Eryurt eponym. Her astrophysics courses, observatory advocacy and the Dilhan Eryurt Astronomi Günleri commemorate different aspects of that work (Küçük, 2020). The recovery of her papers and inscribed Nutuk shows how close these materials came to being lost (Akoğlu, 2025). Google also honoured Eryurt with a commemorative Doodle on 20 July 2020 (Google, 2020). The Puduhepa ve Kız Kardeşleri initiative introduced a Dilhan Ege Eryurt handmade doll and illustrated materials introducing children to notable women in Türkiye (Puduhepa ve Kız Kardeşleri, n.d.). Dilhan Eryurt was also one of ten women portrayed in Esra Sağlık’s 'Bilime ve Sanata Yön Veren Öncü Kadınlar' (Pioneering Women Who Shaped Science and Art) sculpture exhibition, opened in Bodrum on 8 March 2020 (Bodrum Belediyesi, 2020). Recorded honours include a reported Hasan Âli Yücel school prize (1942), Apollo Achievement Award (1969), TÜBİTAK Science Award and reported honorary membership (1977), and TÜBA honorary membership and a National Observatory plaque (1997) (Türkiye Bilimler Akademisi, n.d.; Akoğlu, 1997; Küçük, 2020). New York Astronomy Club and Çankaya Rotary certificates, and Ankara University and METU service plaques, are recorded without secure dates; some dated reports still require confirmation (Küçük, 2020; ATLAS, 2026).

İkeda's named work includes the Gaschütz-Ikeda operator, Ikeda-Nakayama rings and modules, and the Neukirch-Ikeda-Iwasawa-Uchida theorem, whose later influence varied. The Masatoshi Gündüz İkeda Seminar Room at METU and the Masatoshi Gündüz İkeda Research Award of the Mathematics Foundation of Turkey commemorate his research and teaching (Türkiye Bilimler Akademisi, 2018). The Turkish Mathematical Society also awards the Gündüz İkeda Scholarship to mathematics students (Türk Matematik Derneği, n.d.). His Alexander von Humboldt fellowship at Hamburg (1957-1959), colleagues' reminiscences and Eden's (2026) genealogy illuminate other parts of his career and remembrance (Koç, 2003; Eden, 2026). His own honours include the TÜBİTAK Science Award (1979), Mustafa Parlar Foundation Science Service and Honor Award (1994), and TÜBİTAK UEKAE Merit Award (1996) (Matematik Dünyası, 2003). Koç (2003, p. 466) gives 1978 for the Science Award, whereas Matematik Dünyası (2003) and the recorded awards data give 1979.

İnönü's name survives in the İnönü-Wigner contraction and related generalized and anti-İnönü-Wigner contractions; graded and affine variants belong to the same family rather than being counted automatically as separate terms (Dereli, 2007). His scientific bibliographies, historical essays and courses at METU and Sabancı University constitute another legacy, preserving the record of Turkish science (Günergun, n.d.-b; Bahadır, 2018b). The Sevinç-Erdal İnönü Foundation, Erdal İnönü summer schools on finite group representations and on differential-geometric and topological methods in physics, and memorial events carry his name beyond publications (ATLAS, 2026); his former office and its furnishings at the Feza Gürsey Center for Physics and Mathematics are recorded physical reminders of his working life (personal observation communicated to the project, October 8, 2026). His distinctions include the TÜBİTAK Science Award (1974), a reported Wigner Medal (2004), TÜSES appreciation plaque (2005), and İstanbul Kültür University honorary doctorate (2007) (Dereli, 2007; TÜSES, 2017; İstanbul Kültür Üniversitesi, 2007). Honorary doctorates from Boğaziçi, Dicle and Anadolu universities and honorary memberships in TÜBA and the Turkish Chemical Society have no secure dates in the present inventory (ATLAS, 2026).

## 7. Conclusion

The four biographies show distinct scientific careers. Barut maintained research exchanges through international appointments; Eryurt combined stellar modelling with astrophysics teaching and work on observational infrastructure; İkeda developed algebraic seminars and graduate training after migration; İnönü connected theoretical physics, scientific institutions and the history of disciplines. Their routes to and from universities in Türkiye differed. The frozen relationship graph records shared people and institutions, including three connections common to all four careers, but the four scientists did not constitute a single research school; shared connections reflect different roles and periods rather than a unified programme.

The sources are unequal: İnönü has a larger documentary record of public and institutional roles; Barut's international career, and the surviving archives of Eryurt and İkeda, leave different traces. Counts measure neither achievement nor teaching quality. Formal academic genealogies do not record all the students and colleagues reached through courses, visits and meetings. Recollections document life beyond bibliographies, including Barut's problem cards and İkeda's way of approaching questions, but testimony is not independent confirmation. Distinguishing witnesses, official records, dated publications and inferred relations keeps the account revisable; original passages and their narrators remain essential (Stone, 1971; Verboven et al., 2007).

These scientists taught, supervised students, published with collaborators and organized meetings, although the surviving record is uneven. Examining international research, teaching and the history of scientific disciplines illuminates different routes through which scientific communities developed in Türkiye; these four lives do not exhaust the 1926 generation. Differences in archival survival, competing Eryurt and İkeda supervision attributions, uncertain publication identities and catalogue inclusion criteria limit what can be established. Unresolved records remain open questions, while missing graph connections may reflect the limits of the surviving documentation rather than an absence of historical contact.

This study is a pilot for extending source-linked reconstructions beyond individual scientists to institutions and events. Institutional histories can trace staff, archives, functions and changes over time without conflating similarly named organizations; the Feza Gürsey Institute and Feza Gürsey Center for Physics and Mathematics are planned cases. Event-based research can similarly reconstruct programmes, participants, venues and their changes over time. One planned example is the long-running Quantization, Dualities and Integrable Systems (QDIS) workshop series in mathematical physics, whose 23rd edition was held in 2026 (Türk Matematik Derneği, 2026). The wider aim is to build a coherent, extensible archival framework for the recent history of science in Republican Türkiye, with consistent source attribution and room for further documentary correction. In the centenary year of their births, remembering Barut, Eryurt, İkeda and İnönü honours not only what they achieved, but also the scientific future they helped make possible for those who followed.

## Acknowledgements

We thank İlhan İkeda for generously sharing information and sources about his father, Gündüz İkeda; Alp Eden for his guidance, especially on the academic genealogy; and Tekin Dereli for illuminating conversations about all four scientists, particularly Erdal İnönü. We are also grateful to Ilmar Gahramanov, who first brought Dilhan Eryurt’s birth year, 1926, to our attention, and to Mustafa Mullahasanoğlu, who did the same for Asım Orhan Barut. We learned both of these facts before the project took shape, and they helped inspire the idea for the study.

## Data Availability and Project Materials

The public pilot, ATLAS (2026), is accessible at https://foursuns1926.github.io/#/overview and offers a selected source-linked view; its live content is not a certified replication of every table. The frozen research package dated 14 October 2026 contains Pipeline v75 FROZEN, Master Run12-v75, E v75, F Run2, G Run12-v75, K Run3-v75 and P Run2 (R8-normalized), together with reconstructed academic CV and past/future genealogy PDFs for all four scientists. The frozen Master contains 314 registered source identities and 8,419 Evidence entries, with the source-coverage ledger recording its specified intake subset. K intersection counts, G primary doctoral-lineage measures and P catalogue and dated-series figures have distinct inclusion rules, as described in the article.

## Research Process and AI Use Statement

Generative AI contributed extensively to pipeline design and coding; source discovery and examination; extraction, normalization, matching and evidentiary recovery; genealogical, relational and bibliographic analysis; calculations and visualization planning; and manuscript drafting, translation, editing, formatting and quality assurance. Software checks tested consistency but did not independently verify historical claims. The authors determined the questions and interpretations, remain responsible for the evidence and text, and do not claim that every AI-assisted extraction received independent human verification.

## References

1926 Generation Evidence Atlas. (2026). *Four Suns: The 1926 generation* [Public research website]. https://foursuns1926.github.io/#/overview

Akoğlu, A. (1997, November). Astrofizikte öncü bir bilim kadını: Dilhan Eryurt. *Bilim ve Teknik*, (360), 74-80.

Akoğlu, A. (2025, January 22). *Dilhan Eryurt: Çalışmaları, etkisi ve kişisel arşivi*. Sarkaç. https://sarkac.org/2025/01/dilhan-eryurt-calismalari-etkisi-ve-kisisel-arsivi/

Akyıldız, E. (2003, February 25). *Prof. Dr. Masatoshi Gündüz İkeda (1926-2003)* [Memorial address with curriculum vitae]. METU Mathematics Department.

Akyıldız, Y. (n.d.-a). *Asım Orhan Barut’u son gördüğüm yer: O meşhur Edirne Karaağaç Tren İstasyonu* [Personal reminiscence].

Akyıldız, Y. (n.d.-b). *Erdal İnönü anılarım*. İnönü Vakfı. https://www.ismetinonu.org.tr/erdal-inonu-anilarim-prof-dr-yilmaz-akyildiz/

Alpar, A. (2021, June 4). *Erdal İnönü: Bilim, düşünce ve politika*. Sarkaç. https://sarkac.org/2021/06/erdal-inonu-bilim-dusunce-ve-politika/

Asım Orhan Barut Biography Archive. (n.d.). *Hakkında söylenenler* [Collected recollections by named contributors]. http://asimorhanbarut.com/hakkinda-soylenenler/

Atçıl, A., Günaydın, S., Kami, G., & Karaarslan, A. (2022). Building a digital Tabaqat: Challenges, opportunities, and research prospects. *Journal of the Ottoman and Turkish Studies Association*, 9(2), 243-266. doi:10.2979/jottturstuass.9.2.27

Atçıl, A., & Kami, G. (2022). Studying professional careers as hierarchical networks: A case study on the careers of chief judges in the Ottoman Empire (1516-1622). *Journal of Historical Network Research*, 7(1), 1-32. doi:10.25517/jhnr.v7i1.113

Bahadır, O. (2018a, October 15). *Astrofizikte öncü Dilhan Eryurt*. Sarkaç. https://sarkac.org/2018/10/astrofizikte-oncu-dilhan-eryurt/

Bahadır, O. (2018b, October 30). *Erdal İnönü ve bilim tarihi*. Sarkaç. https://sarkac.org/2018/10/erdal-inonu-ve-bilim-tarihi/

Bahadır, O. (2019, August 9). *Asım O. Barut’a göre Schrödinger’in dalga mekaniği*. Sarkaç. https://sarkac.org/2019/08/asim-baruta-gore-schrodingerin-dalga-mekanigi/

Barut, A. O. (n.d.). *Kendi el yazısıyla yaşam öyküsü* [Autobiographical manuscript]. Asım Orhan Barut Biyografi Sitesi.

Barut Memorial Lecture. (1998-2004). [Four original event posters, Boğaziçi University].

Bodrum Belediyesi. (2020, March 9). *Kadınlar Günü Bodrum’da dolu dolu geçti* [Municipal event report]. https://www.bodrum.bel.tr/haber.php?id=8043

Demir, R. (2003). Bilim tarihi ve Cumhuriyet dönemindeki bilimsel çalışmalar. In E. Kâhya, M. Dosay Gökdoğan, R. Demir, H. G. Topdemir, & Y. Unat (Eds.), *Türkiye'de bilim tarihi araştırmalarının dünü ve bugünü* (pp. 111-117). Ankara Üniversitesi Dil ve Tarih-Coğrafya Fakültesi Yayınları.

Dereli, T. (2007, December 1). *Erdal İnönü’nün akademisyenliği ve fizik çalışmaları*. Bilim ve Gelecek. https://bilimvegelecek.com.tr/index.php/2007/12/01/erdal-inonunun-akademisyenligi-ve-fizik-calismalari

Dereli, T. (n.d.). [Untitled talk transcript concerning Erdal İnönü and METU; attribution from file provenance]. Research corpus, 1926 Generation Evidence Atlas.

Dowling, J. P. (1998). Asim Barut: A personal tribute. *Foundations of Physics*, *28*(3), 357-359. doi:10.1023/A:1018751625175

Duru, İ. H. (1995). *Prof. Dr. Asım Orhan Barut (1926-1994)* [Memorial recollection, preserved in Fizik Hocalarımızla Anılar].

Eden, A. (2026, March 24). *Masatoshi Gündüz İkeda: Akademik bir soyağacı için başlangıç* [Unpublished manuscript].

Eden, A., & Irzık, G. (2012). German mathematicians in exile in Turkey: Richard von Mises, William Prager, Hilda Geiringer, and their impact on Turkish mathematics. *Historia Mathematica*, *39*(4), 432-459. doi:10.1016/j.hm.2012.07.002

Google. (2020, July 20). Celebrating Dilhan Eryurt [Google Doodle]. Google Doodles. https://doodles.google/doodle/celebrating-dilhan-eryurt/

Gökdoğan, M. D. (2004). Türk matematik tarihi literatürü (Cumhuriyet dönemi). *Türkiye Araştırmaları Literatür Dergisi*, (4), 91-102.

Günergun, F. (n.d.-a). *Erdal İnönü (1926-2007): Physicist, politician and historian of science*. Bilim Tarihi. https://www.bilimtarihi.org/bilimadamlari/inonu/biography.htm

Günergun, F. (n.d.-b). *Erdal İnönü’nün bilim tarihi yayınları ve konferansları*. Bilim Tarihi. https://bilimtarihi.org/inonu.htm

Günergun, F., & Ata, K. (2007). İstanbul Üniversitesi’nde fen bilimlerinde araştırmanın kurumsallaşması: 1933 Reformu’nu izleyen otuz yıl içinde yapılan doktoralar. In N. K. Aras, E. Dölen, & O. Bahadır (Eds.), *Türkiye’de üniversite anlayışının gelişimi 1861-1961* (pp. 163-189). TÜBA.

Gürses, M. (2026, June 5). *Erdal Bey’le anılarım*. Sarkaç. https://sarkac.org/2026/06/erdal-beyle-anilarim/

Hacınlıyan, A. (2009). *Erdal İnönü* [Conference text]. XVI. Ulusal Mekanik Kongresi.

Hortaçsu, M. (n.d.). *Erdal İnönü* [Unpublished recollection, speech transcript in the research corpus].

Hyvönen, E., Leskinen, P., Tamper, M., Rantala, H., Ikkala, E., Tuominen, J., & Keravuori, K. (2019). BiographySampo: Publishing and enriching biographies on the Semantic Web for digital humanities research. In P. Hitzler et al. (Eds.), *The Semantic Web: ESWC 2019* (Lecture Notes in Computer Science, Vol. 11503, pp. 574-589). Springer. doi:10.1007/978-3-030-21348-0_37

Inomata, A., Wilson, R., & van der Merwe, A. (1993). To Asim Orhan Barut on his sixty-fifth birthday. *Foundations of Physics*, *23*(2), 172-176. doi:10.1007/BF01883621

İnönü, E. İ. (1952). Interpretation of large ionization bursts observed at high altitudes in high pressure chambers under thick shields [Doctoral dissertation, California Institute of Technology]. CaltechTHESIS. https://doi.org/10.7907/4NYG-0E88

İnönü, E. (1973, November). Türk fiziğinin son elli yılı. *Bilim ve Teknik*, (72), 9-15.

İnönü, E. (1978). Curriculum vitae [*Curriculum vitae*]. UNESCO, document 254027eng.

İnönü, E. (1997, January). Erdal İnönü’nün gözüyle Sait Akpınar. *Bilim ve Teknik*, (350).

İstanbul Kültür Üniversitesi. (2007). Erdal İnönü: Senato kararı (25 Ocak 2007) ve rektörün konuşması (21 Şubat 2007) [Institutional records].

Kalaycıoğulları, İ. (2010, September). Yıldız evrimi teorisinin öncülerinden Prof. Dr. Dilhan Eryurt [Interview with D. Eryurt]. *TÜBA Günce*, (41), 15-18.

Kara, S. (2023, January). Bilim çizgi: Gündüz İkeda [Illustrated biography]. Bilim ve Teknik, (662), 30-31. https://bilimteknik.tubitak.gov.tr/e-arsiv/sayi-662/

Karaesmen, E. (2020, September 3). *Bir Cumhuriyet değeri: Dilhan Ege Eryurt*. Cumhuriyet. https://www.cumhuriyet.com.tr/yazarlar/olaylar-ve-gorusler/bir-cumhuriyet-degeri-dilhan-ege-eryurt-prof-dr-erhan-karaesmen-1763051

Karakaş, C. F. (2018). *Yargıtay mazisinde (I) bir astrofizikçi: Prof. Dr. Dilhan Eryurt* [Biographical and archival memoir].

Koç, C. (2003). Professor Masatoshi Gündüz Ikeda: A life devoted to mathematics. *Turkish Journal of Mathematics*, *27*(4), 461-472.

Köse, M. (2024, December 27). *Dilhan Eryurt*. Türk Dünyası Ansiklopedisi. https://turkdunyasiansiklopedisi.gov.tr/detay/799/Dilhan-Eryurt

Küçük, İ. (2020). Dilhan Eryurt ve bize bıraktıkları. *Turkish Journal of Astronomy and Astrophysics*, 1(1), 1-3.

Langlands, R. P. (n.d.-a). *Benim tanıdığım Cahit Arf* [Personal recollection].

Langlands, R. P. (n.d.-b). *Robert Langlands’tan Türk okurlarına mektup* [Personal letter, preserved in a 2025 compilation; original date not stated].

Malatya Gazeteciler Cemiyeti. (2022, February 10). Malatya’nın fizik dehası: Asım Orhan Barut [Reproduction of a 1940 school photograph and family recollection]. https://www.malatyagazetecilercemiyeti.org/m/d/6641/malatya-n%E8%84%B9n-fizik-dehas%E8%84%B9-as%E8%84%B9m-orhan-barut

Matematik Dünyası. (2003). Aramızdan ayrılanlar: Masatoshi Gündüz İkeda (1926-2003) [Memorial dossier with signed recollections]. *Matematik Dünyası*, Winter, 38-41.

Mathematics Genealogy Project. (n.d.). *Mathematics Genealogy Project* [Academic genealogy database]. https://www.mathgenealogy.org/

METU astronomy facilities report. (n.d.). [Unattributed archival document on astronomical equipment; descriptive title, original file retained in the frozen research collection]. Research source collection of the 1926 Generation Evidence Atlas.

Odabaşı, H. (n.d.). *Prof. Dr. Erdal İnönü (1926-2007)* [Personal recollection]. Fizik Hocalarımızla Anılar.

ODTÜ Mathematics Department. (2003). *ODTÜ öğretim üyeleri listesine gönderilen elektronik postalar* [Memorial email compilation, February-March 2003; archived August 4, 2005]. Internet Archive.

Oralalp, F. (1995, February). Fizikte çığır açan büyük kaybımız: Asım Orhan Barut [Memorial dossier with contributions by H. Beker and others]. *Bilim ve Teknik*, 54-63.

Prof. Dr. Masatoshi Gündüz Ikeda. (n.d.). *Prof. Dr. Masatoshi Gündüz Ikeda* [Archived biographical profile; snapshot November 25, 2006]. Internet Archive.

Özel, M. E. (2008, September 8). *Erdal İnönü ve Çanakkale* [Conference presentation reproducing the 2005 Moseley workshop programme]. Ulusal Astronomi Toplantısı, Çanakkale.

Puduhepa ve Kız Kardeşleri. (n.d.). *Dilhan Ege Eryurt ilham seti: Kitap ve bez bebek* [Project catalogue]. https://puduhepavekizkardesleri.com/products/dilhan-ege-eryurt-seti

Saçlıoğlu, C. (n.d.). *Prof. Dr. Erdal İnönü (1926-2007)* [Memorial account]. Fizik Hocalarımızla Anılar.

Saçlıoğlu, C. (2013, June 6). *Erdal Bey* [Personal memorial account; original date confirmed in Sabancı University’s 2020 notice]. GazeteSU (archived). https://gazetesu.sabanciuniv.edu/en/node/6287

Sanyal, D. K., Dey, S., & Das, P. P. (2020). gm-index: A new mentorship index for researchers. *Scientometrics*, *123*(1), 71-102. doi:10.1007/s11192-020-03384-x

Serdaroğlu, M. (n.d.). *Erdal İnönü* [Memorial speech]. Fizik Hocalarımızla Anılar.

Sertöz, A. S. (2001). *Cahit Arf: Bir efsane böyle geçti* [A play in one act].

Sertöz, A. S. (2013). *A scientific biography of Cahit Arf (1910-1997)* [Preprint]. arXiv:1301.3699. https://arxiv.org/abs/1301.3699

Stone, L. (1971). Prosopography. *Daedalus*, *100*(1), 46-79.

Tok, G. (1996, October). Uzakdoğulu bir Türk matematikçisi: Gündüz İkeda. *Bilim ve Teknik*, 74-79.

Tozar, Z. (1994, February). Adını matematiğe vermiş bir bilimcimiz: Cahit Arf. *Bilim ve Teknik*, 72-80.

Türk Matematik Derneği. (n.d.). *Bursiyerlerimiz*. https://tmd.org.tr/bursiyerlerimiz/

Türk Matematik Derneği. (2026, April 24). 23. Quantization, Dualities and Integrable Systems Çalıştayı [Event report]. https://tmd.org.tr/desteklenen-etkinlikler/

Türkiye Bilimler Akademisi. (n.d.). Dilhan Eryurt [Honorary-member biographical record; archival copy captured 2012].

Türkiye Bilimler Akademisi. (2018, May 3). *Masatoshi Gündüz İkeda Research Award to TÜBA GEBİP member Sinem Çelik Onaran*. TÜBA news page

TÜSES. (2010, November 6). *Kılıçdaroğlu, Erdal İnönü’yü anma programına katıldı* [Reproduction of a Zaman news report]. TÜSES press archive.

TÜSES. (2017, August 20). Erdal İnönü’ye armağan toplantısı: Armağan sunumu [Archived transcript of a 2005 appreciation-ceremony event]. TÜSES event archive.

Uludağ, M. E. (2020, October 4). Maarif Vekaletinin İftihar Kitabı [Account and reproduction of an original volume]. Milat Gazetesi. https://www.milatgazetesi.com/maarif-vekaletinin-iftihar-kitabi

Usta, G., Özarslantürk, A., & Kuluman, F. (2025). *From bibliographic islands to semantic networks: A human-in-the-loop knowledge graph pipeline for the ITU Engineering History Collection* [Preprint]. SSRN. doi:10.2139/ssrn.5965914

Verboven, K., Carlier, M., & Dumolyn, J. (2007). A short manual to the art of prosopography. In K. S. B. Keats-Rohan (Ed.), *Prosopography approaches and applications: A handbook* (pp. 35-70). Unit for Prosopographical Research, Linacre College.

Yalçın, C. (2007). *Bilimin ve siyasetin beyefendisi Erdal İnönü* [Personal recollection]. İnönü Vakfı. https://www.ismetinonu.org.tr/bilimin-ve-siyasetin-beyefendisi-erdal-inonu-prof-dr-cengiz-yalcin/